\documentclass[10pt,letterpaper,leqno]{article}
\usepackage[textwidth=6.28in,textheight=8.65in,centering]{geometry}
\usepackage{mathtools,amssymb,amsthm,booktabs,graphicx,float,xcolor}
\definecolor{linkblue}{RGB}{16,64,107}
\usepackage[colorlinks=true,allcolors=linkblue,bookmarksnumbered=true]{hyperref}
\usepackage[noabbrev,nameinlink]{cleveref}
\numberwithin{equation}{section}
\usepackage{aliascnt}
\newtheorem{theorem}{Theorem}[section]
\newaliascnt{lemma}{theorem}
\newtheorem{lemma}[lemma]{Lemma}
\aliascntresetthe{lemma}
\newaliascnt{proposition}{theorem}
\newtheorem{proposition}[proposition]{Proposition}
\aliascntresetthe{proposition}
\newaliascnt{corollary}{theorem}
\newtheorem{corollary}[corollary]{Corollary}
\aliascntresetthe{corollary}
\theoremstyle{definition}
\newaliascnt{example}{theorem}

\aliascntresetthe{example}
\crefname{example}{Example}{Examples}
\crefname{theorem}{Theorem}{Theorems}
\crefname{lemma}{Lemma}{Lemmas}
\crefname{corollary}{Corollary}{Corollaries}
\crefname{proposition}{Proposition}{Propositions}
\crefname{figure}{Figure}{Figures}
\crefname{table}{Table}{Tables}
\newenvironment{keywords}{\par\smallskip\noindent\small\textbf{Keywords.}\ }{\par}
\newenvironment{MSCcodes}{\par\smallskip\noindent\small\textbf{2020 Mathematics Subject Classification.}\ }{\par}
\ifdefined\pdfinfoomitdate
  \pdftrailerid{}
\fi
\newcommand{\R}{\mathbb{R}}
\newcommand{\E}{\mathbb{E}}
\newcommand{\Prob}{\mathbb{P}}
\newcommand{\ind}{\mathbf{1}}
\newcommand{\dd}{\mathop{}\!\mathrm{d}}

\DeclareMathOperator{\Var}{Var}
\DeclareMathOperator{\supp}{supp}

\hypersetup{pdftitle={Same Pairwise Distributions, Different Portfolio Tail Risk},pdfauthor={Zhengpu Zhao},
 pdfsubject={Bounding Expected Shortfall and Valuing Complete Observations under Log-Concavity}}
\begin{document}
\begin{center}
{\LARGE\bfseries Same Pairwise Distributions,\\Different Portfolio Tail Risk\par}
\medskip
{\large Bounding Expected Shortfall and Valuing\\Complete Observations under Log-Concavity\par}
\bigskip
{\large Zhengpu Zhao\par}
\smallskip
\href{mailto:zhengpu@berkeley.edu}{\texttt{zhengpu@berkeley.edu}}
\end{center}
\medskip
\begin{abstract}
Pairwise distributions of bounded losses determine the variance
of a linear portfolio. We study when they also determine expected
shortfall. On a compact cube of fixed dimension $d\ge3$, assume
the negative log density has curvature at least $\kappa\ge0$.
Given pair laws with consistent means and variances and positive
definite covariance, nested finite programs recover in the limit
all attainable shortfalls for any continuous loss.
For a nonconstant linear loss and tail mass $0<q<1$, suppose one
admissible density satisfies a stronger bound on an interior ball
centered on its quantile plane. The pairs then identify expected
shortfall exactly when at most two weights are nonzero. Otherwise
an open interval of shortfalls is attainable at the same quantile.
When every weight is nonzero, we derive and attain the local
asymptotic minimax mean squared error from independent complete and
partial observations near a product law with positive $C^2$ marginal
densities and curvature uniformly above $\kappa$. The risk scales
as $1/n$ for $n$ complete observations even with arbitrarily large
partial samples. With unknown margins, shifting a small budget
share from complete observations to one subset
improves asymptotic precision exactly when its relative price is
below the fraction of excess-loss variance it explains.
\end{abstract}


\section{Introduction}
Suppose a risk manager knows the joint distribution of losses
for every pair of positions. The manager must decide whether expected
shortfall, the average loss in a specified upper fraction of
scenarios, exceeds a limit. Within the jointly Gaussian model
the pairs determine the entire law. We ask how much uncertainty
remains under log-concavity with a lower bound on the curvature
of the negative log density.

If the pair laws are unknown, a pair may cost less to observe
than the complete vector. We show when buying pairs improves
asymptotic precision near independence at equal cost.

Samworth \cite[section~6, problem~2]{samworth} asks how best to
use partial observations in log-concave density estimation, even
when some marginal densities are known. We study one functional
of the joint law. Gladkov, Kolesnikov, and Zimin \cite{gladkov}
optimize over laws with prescribed lower-dimensional margins.
Dhara, Das, and Natarajan \cite{dhara} bound worst-case expected
shortfall for discrete losses with univariate and bivariate
information. Their convex program allows general pair graphs
and admits a smaller formulation on trees.

Mixing laws preserves common margins but can destroy log-concavity.
We recover the attainable set without assuming it is an interval.
On a compact cube we test curvature by smoothing at successively
finer scales. For each continuous loss and each finite level, an
atomic law can match the tests while preserving an optimal cutoff and
the expected excess above it. The resulting outer sets converge to the attainable
set (\cref{sec:global}). Sampled pairs give simultaneous confidence
sets.

Suppose a linear portfolio has at least three nonzero weights
and an admissible density has a strict curvature margin on an
interior ball centered on its quantile plane. Within this ball
we can raise or lower the tail mean while preserving every pair
distribution and the mass on each side of the plane.
\Cref{thm:local} treats general linear observations.

If every weight is nonzero, we can preserve every proper marginal.
The perturbation score has zero conditional mean given any proper
subset of coordinates but nonzero covariance with the excess above
the cutoff. At a product law the excess therefore has a nonzero
interaction involving all coordinates. Only complete observations
reduce its contribution to the leading mean squared error.

Berrett \cite[Proposition~7, Theorem~8, and Appendix~C]{berrett}
derives pooling weights at product laws and a local risk bound
for linear functionals, and discusses nonlinear targets through
their influence functions. For shortfall the cutoff depends on
the law. We derive a sharp risk bound near a product law with
positive $C^2$ marginal densities and uniformly strict curvature.
All weights are nonzero but may differ in sign and size.

With unknown margins we estimate the cutoff from complete draws
and pool estimates of each component of the excess over samples
containing its coordinates. Each ratio of partial to complete
sample sizes may tend to any value from zero to infinity.
For the matching lower bound we perturb the product law using
polynomial scores. The perturbations respect the curvature bound
and preserve the law of every subset for which this ratio diverges.
The argument also covers exact pairs (\cref{sec:sample}).

When margins are unknown, a subset's critical price relative to a
complete observation is the fraction of excess-loss variance it
explains at the product law (\cref{sec:design}).
For three equally weighted losses we determine the range of the Sarmanov interaction allowed
by a strong curvature bound and prove strict monotonicity of
shortfall for small tail masses. Changing this interaction leaves
every pair law fixed yet reverses the ranking of two sampling
plans by asymptotic mean squared error at the same cost and
confidence level (\cref{prop:purchase}).

\section{Recovering the attainable set by finite programs}\label{sec:global}

We encode pair laws and curvature by countably many closed
constraints on expectations. Each feasible shortfall at a finite
level has an atomic realization. For each value surviving all
levels, compactness gives an admissible law realizing it.

\subsection{Pairwise information and expected shortfall}\label{sec:setup}
Let $X=(X_1,\ldots,X_d)$ have law $\sigma$ on $K=[-1,1]^d$, with
$d\ge3$. In the population problem we are given the law of
$(X_i,X_j)$ for each $i<j$. We assume these laws give consistent
coordinate means and variances and a positive definite covariance
matrix, as required for a joint Lebesgue density.

Fix $\kappa\ge0$. Call $\sigma$ admissible at curvature $\kappa$
if the finite measure
\begin{equation}\label{eq:tilt}
  \nu(\dd x)=W(x)\sigma(\dd x),\qquad
  W(x)=\exp(\kappa\|x\|_2^2/2)
\end{equation}
has a log-concave Lebesgue density on $\R^d$. This is ordinary
log-concavity of the density $f$ of $\sigma$ when $\kappa=0$
and strong log-concavity when $\kappa>0$. The density may vanish
on part of $K$. In the interior of its positive set,
$-\nabla^2\log f\succeq\kappa I$ wherever the log density is
twice differentiable. We allow nonsmooth log densities.

For a continuous loss $L:K\to[-1,1]$, fix an upper tail mass
$0<q<1$. Following Rockafellar and Uryasev \cite{rockafellar},
we write expected shortfall, also called conditional value at
risk (CVaR), at confidence $1-q$ as
\begin{equation}\label{eq:shortfall}
 H_q(\sigma)=\min_{t\in[-1,1]}J_\sigma(t),\qquad
 J_\sigma(t)=t+q^{-1}\int (L(x)-t)_+\,\sigma(\dd x).
\end{equation}
We write $H_q(f)$ when specifying the density. The left and right
derivatives of the objective on $\R$ are $1-\Prob(L\ge t)/q$ and
$1-\Prob(L>t)/q$. Thus a minimizing strike satisfies
$\Prob(L>t)\le q\le\Prob(L\ge t)$. The tail mean uses just enough
mass at the cutoff to reach $q$. The smallest minimizing strike is
the $(1-q)$-quantile, or value at risk (VaR). Restricting strikes
to $[-1,1]$ leaves the minimum unchanged. At $q=1$ the formula
gives the mean.

Let $\mathcal F$ be the admissible laws with the prescribed pair
distributions. They give the attainable set
\[
 \mathcal A_q=\{H_q(\sigma):\sigma\in\mathcal F\}.
\]
The pair laws identify expected shortfall if this set is a
singleton. For a limit $b$, call $H_q>b$ a breach. Several
attainable values can still give a unique verdict if they all
lie on the same side of the limit, with equality counted as
compliance.

The confidence sets for $\mathcal A_q$ in \cref{sec:bands}
allow dependence between pair samples. In \cref{sec:sample} we
estimate $H_q(\sigma)$ from independent complete and partial
draws from $\sigma$.

\subsection{Testing curvature by smoothing}
For $j=0,1,\ldots$ set $r_j=2^{-j}$. For $a\in\R^d$ put
\[
 T_{j,a}(x)=W(x)\prod_{i=1}^d (1-|x_i-a_i|/r_j)_+,\qquad
 B_j(a)=\int T_{j,a}\,\dd\sigma .
\]
\begin{lemma}\label{lem:tent}
For a probability $\sigma$ on $K$ with nonsingular covariance, the
tilted measure \eqref{eq:tilt} has a log-concave density if and only if
\begin{equation}\label{eq:tent}
 B_j(a)B_j(b)\le B_j((a+b)/2)^2
\end{equation}
for every $j$ and all $(a,b)$ in a fixed dense subset of $\R^{2d}$.
\end{lemma}
\begin{proof}
Each unweighted tent factor is positive and concave on its open
support, hence the product kernel is log-concave. Convolving it with
a log-concave density of $\nu$ gives a log-concave $B_j$ by
Pr\'ekopa's theorem \cite[Theorem~7]{prekopa}.

Conversely, $B_j$ is continuous by dominated convergence. Thus
\eqref{eq:tent} extends to all centers and iteration at dyadic
fractions gives log-concavity by continuity, with zero endpoint
products automatic. Each factor integrates to $r_j$, so
$B_j/(r_j^d\nu(K))$ is the density of a draw from $\nu/\nu(K)$ plus
independent noise supported on $[-r_j,r_j]^d$. These laws converge
weakly to $\nu/\nu(K)$. The tilt preserves support, which spans
$\R^d$ affinely by nonsingularity. Log-concavity passes to the weak
limit, and full dimension gives a log-concave density
\cite[Proposition~3.6 and Theorem~2.7]{wellner}.
\end{proof}

\subsection{Preserving the tail when replacing a law by atoms}

Matching the expected excess at a minimizing strike preserves the
objective there. To keep the strike optimal, we also match the mass
allocated to the tail. We combine the lower-tail allocation of Acerbi and Tasche
\cite[(3.4)--(3.7)]{acerbi}, applied to the negative of the loss,
with finite cubature \cite[Corollary~2]{bayer}. For general bounded losses we minimize
over all real strikes.

\begin{lemma}\label{lem:contact}
Given a probability $\sigma$ on a compact metric space $S$, $M$
continuous real tests $g_i$ and $p$ continuous losses $L_j$ with tail
masses $q_j\in(0,1]$, some probability on at most $M+2p+1$
points matches the test expectations and all shortfalls. One chosen
minimizing strike per loss remains optimal.
\end{lemma}
\begin{proof}
For the chosen strikes $t_j$, keep all allocations allowed at ties
by lifting $\sigma$ to the compact graph
\[
 G=\{(x,u)\in S\times[0,1]^p:
 u_j(L_j(x)-t_j)=(L_j(x)-t_j)_+\ \text{for all }j\}.
\]
Set $u_j=1$ above $t_j$ and zero below. On the tie set take a
constant fraction making $\E u_j=q_j$, possible by the cutoff
inequalities. For a null tie set take zero there.

On $G$ consider the continuous map
\[
 (x,u)\longmapsto
 \big((g_i(x))_{i=1}^M,(u_j,(L_j(x)-t_j)_+)_{j=1}^p\big)
 \in\R^{M+2p}.
\]
By Carath\'eodory's theorem the convex hull of the range is compact,
so it contains the mean by separation. The theorem represents this
mean by at most $M+2p+1$ atoms on $G$. Write $\E_*$ for expectation
under this law. For every strike $s$,
\[
 s+q_j^{-1}\E_*(L_j-s)_+
 \ \ge\ s+q_j^{-1}\E_*[u_j(L_j-s)]
 \ =\ q_j^{-1}\E_*[u_j L_j].
\]
At $s=t_j$ equality holds and the matched excess recovers the
shortfall. Project the atoms to $S$.
\end{proof}

\begin{proposition}[Sharp support count]\label{prop:count}
If $S$ is connected and $p\ge1$, $N=M+2p$ atoms suffice in
\cref{lem:contact}, including preservation of the chosen strikes.
For every $M,p\ge1$ this count can be necessary even for polynomial
tests and losses on an interval and without preserving the strikes.
\end{proposition}
\begin{proof}
The fibers of $G$ over $S$ are products of points and intervals.
Two disjoint compact pieces separating the graph would therefore
project to disjoint compact pieces separating $S$. Hence $G$ and
its continuous image in $\R^N$ are connected. Every real linear projection of the image is
therefore an interval. The Hanner--R{\aa}dstr\"om
theorem \cite[Theorem~1.5]{barany} represents the mean by $N$ or
fewer points of this image.

For necessity take the uniform law on $N$ distinct sites $x_i\in[0,1]$.
Form $p$ disjoint pairs of sites. Interpolate a polynomial loss $L_j$
equal to $1/2$ and $1$ on pair $j$ and $-1$ at the remaining sites.
At common tail mass $q=2/N$, every shortfall is $3/4$ and zero is
a minimizing strike. The losses can be scaled to unit bounds afterward.

Put $H=\sum_j(L_j)_+$. Since $H$ is polynomial near each site,
Hermite interpolation gives a polynomial $b_0$ matching its values
and derivatives there. The ratio $(H-b_0)/\prod_i(x-x_i)^2$ extends
continuously across all sites. For $c$ above its maximum, the test
$b=b_0+c\prod_i(x-x_i)^2$ satisfies $b\ge H$ with equality exactly
at the sites. Use $M-1$ additional polynomials, each picking out a
different unpaired site by its indicator values on the sites.

Any matching law has $\E(L_j)_+\ge3q/4$ by evaluation at zero.
Since $\E b=3pq/4$, equality holds for every $j$ and the law is
supported on the sites. Zero remains optimal with no tie, forcing
mass $q$ on each pair. Its two losses must average to $3/4$, so each
site in the pair gets mass $1/N$. The remaining tests and normalization
fix all unpaired masses.
\end{proof}

\subsection{An exact hierarchy}

Fix a dense sequence of center pairs in $\R^{2d}$. At level $n\ge0$
let $D_n$ be the probabilities on $K$ satisfying two requirements.
\begin{enumerate}
\item Match $\E[X_i^a X_j^b]$ to the given pair laws for $i<j$
and integers $0\le a,b\le n$.
\item Impose \eqref{eq:tent} at scales $0,\ldots,n$ for each of the
first $n+1$ center pairs, using their exact midpoints.
\end{enumerate}
There are at most $d\,n+\binom d2 n^2$ distinct nonconstant
monomials and $3(n+1)^2$ tent functions. We bound the total
number of tests by $d_n=(d^2+3)(n+1)^2$.
If several pairs specify the same monomial, we retain all constraints
on its expectation. The sharpness in \cref{prop:count} concerns
arbitrary tests and need not hold for this particular list.

Let $A_n$ be the set of shortfalls $H_q$ of laws in $D_n$ on at
most $d_n+2$ atoms. Their nonnegative weights sum to one and their
locations range over $K$. A fixed grid can exclude feasible laws.
For each atomic law it suffices to minimize over its atom losses.
The objective is affine between consecutive losses with exterior
slopes $1-1/q$ and $1$.

\begin{theorem}\label{thm:exact}
The sets $A_n$ are compact and nested, with
\[
 A_n=H_q(D_n),\qquad
 \mathcal A_q=\bigcap_{n\ge0} A_n .
\]
If $\mathcal F$ is nonempty then both sharp endpoints are attained,
$\min A_n\uparrow\min\mathcal A_q$, $\max A_n\downarrow\max\mathcal A_q$
and $A_n$ converges to $\mathcal A_q$ in Hausdorff distance.
If $\mathcal F$ is empty, some $A_n$ is empty.
The set identities and convergence extend to the joint range of
$p$ shortfalls with $d_n+2p$ atoms.
\end{theorem}
\begin{proof}
The $D_n$ are nested and weakly closed in the compact space of
probabilities on $K$, since the tested functions are continuous.
Their intersection fixes all pair laws by polynomial approximation
on the square, hence fixes the nonsingular covariance. By
\cref{lem:tent} the intersection equals $\mathcal F$.

Under weak convergence the objectives in \eqref{eq:shortfall}
converge pointwise in the strike. A common Lipschitz bound and a
finite strike net give uniform convergence, hence continuity of
$H_q$. By \cref{prop:count}, $A_n=H_q(D_n)$, so the images are
compact and nested despite the growing support budgets. For any
value in all $A_n$, its preimages in $D_n$ are nested nonempty
compact sets. Their intersection gives a single law in $\mathcal F$
realizing the value. This proves the identity and the empty case.

For $\mathcal F\ne\varnothing$ the intersection of the $A_n$ is compact
and nonempty.
If points of $A_n$ stayed a fixed positive distance from it along
a subsequence, a further subsequence would converge in $A_0$ to a
point of every $A_n$, a contradiction. This proves Hausdorff and
endpoint convergence. The same argument applies to the continuous
vector of $p$ shortfalls.
\end{proof}

\paragraph{Certification at a finite level}
Suppose $\mathcal F\ne\varnothing$ and the limit is $H_q\le b$.
To certify a verdict for every admissible law, take global bounds
$\ell\le\min A_n$ and $u\ge\max A_n$. Since $\mathcal A_q\subseteq A_n$,
$u\le b$ certifies compliance and $\ell>b$ certifies a breach.
A local optimum alone certifies neither.
By \cref{thm:exact} a finite level settles the question if
$\max\mathcal A_q<b$ or $\min\mathcal A_q>b$. At
$\max\mathcal A_q=b$, convergence alone gives no finite certificate.
Opposite verdicts are attainable exactly when
$\min\mathcal A_q\le b<\max\mathcal A_q$.

An admissible law with shortfall $h$ gives the error bound
$0\le\max A_n-\max\mathcal A_q\le\max A_n-h$. An analogous
bound holds at the lower endpoint.

\subsection{When the pair laws are sampled}\label{sec:bands}

Berrett and Samworth \cite{berrettsamworth} test compatibility using
samples on overlapping coordinate sets. To cover the entire attainable set, we project
a confidence region subject to shape constraints, following Kuusela
and Stark \cite{kuusela}. For each pair $i<j$, assume an i.i.d.\
stream from its true law. Different streams may be dependent.
At each report use a prefix of each stream. The data may determine
the prefix lengths, program level and losses to report.

Fix $0<\alpha<1$ in advance. For integer powers $a,b\ge0$ and prefix length
$m\ge1$ put $k=\lfloor\log_2 m\rfloor$, $w_j=1/[(j+1)(j+2)]$ and
\[
 x=\log\frac{2\binom d2}{\alpha w_a w_b w_k},\qquad
 \eta=\sqrt{2x/2^k},\qquad r_m(a,b)=\frac{x}{m\eta}+\frac{\eta}{2}.
\]
At level $n$, for $0\le a,b\le n$, replace the equality for
$\E[X_i^a X_j^b]$ by an interval of radius $r_m(a,b)$ around
the corresponding sample mean, clipped to $[-1,1]$.
Use $[-1,1]$ for an unobserved pair. Write $\widehat D_n$ for the
laws satisfying the current intervals and the level-$n$ tent tests.

\begin{theorem}\label{thm:bands}
Assume the true pairs give consistent means and variances and
a positive definite covariance matrix.
With probability at least $1-\alpha$, simultaneously for all reports,
levels and finite lists of $p$ continuous losses with tail masses in
$(0,1]$, the joint attainable set lies in the joint range over
$\widehat D_n$ computed with $d_n+2p$ atoms.
As all prefix lengths and the level tend to infinity, almost surely
these outer sets converge in Hausdorff distance for every fixed list
if $\mathcal F$ is nonempty. If $\mathcal F$ is empty they are
eventually empty.
\end{theorem}
\begin{proof}
Use a dyadic confidence sequence \cite{howard}. Fix a pair, powers
and block $2^k\le m<2^{k+1}$. For the centered monomial $Z_\ell$ at
draw $\ell$, the log moment generating function has value and slope
zero at zero. Its second derivative is at most one, being a variance
on an interval of length two under exponential reweighting. Thus
\[
 \exp\left(\pm\eta\sum_{\ell=1}^m Z_\ell-m\eta^2/2\right)
\]
is, for each fixed sign, a nonnegative supermartingale starting at
one in this stream's own filtration. Stop at the first crossing of
$e^x$ in the block or at the block end. Either tail can fail only
on a crossing, so the total failure probability is at most $2e^{-x}$.
Summing over pairs, powers and blocks gives at most $\alpha$, since
$\sum_{j\ge0}w_j=1$. On the resulting event
$\mathcal F\subseteq\widehat D_n$ for all prefixes and levels.
This pathwise inclusion allows adaptive reporting even with dependent
streams. Apply \cref{prop:count} to each list.

By summability only finitely many blocks across all pairs and powers
fail almost surely. Hence all true moments are eventually covered
at once. Each fixed moment has radius tending to zero. Every weak
subsequential limit of laws from the current sets therefore has the
prescribed pair moments and passes every tent test. It belongs to
$\mathcal F$ by \cref{lem:tent}. Compactness now forces eventual
emptiness if $\mathcal F$ is empty and otherwise gives convergence
as in \cref{thm:exact}. The same event works for every fixed list.
\end{proof}

\paragraph{Simultaneous decisions}
For $\mathcal F\ne\varnothing$ and an inclusive limit $b$, write
$\widehat A_n=H_q(\widehat D_n)$ for the current range. On the
coverage event in \cref{thm:bands}, $\widehat A_n$ contains both
extrema of $\mathcal A_q$, so global bounds on $\widehat A_n$
give the same certificates. If $\min\mathcal A_q\le b<\max\mathcal A_q$,
the probability of ever obtaining $\max\widehat A_n\le b$ or
$\min\widehat A_n>b$ from a nonempty range is at most $\alpha$,
even with adaptive reporting. If instead $\max\mathcal A_q<b$ or
$\min\mathcal A_q>b$, almost sure convergence gives the corresponding
strict inequality for all sufficiently late reports as the level and
all prefix lengths diverge.

Intersecting the current intervals with all earlier intervals
could perpetuate an early error and prevent almost sure convergence.
The proof also permits deterministic blockwise upper bounds for
$x$ and any deterministic positive blockwise choice of $\eta$
for which each fixed moment's radius still tends to zero.

\paragraph{One atomic law for many losses}
The atoms in \cref{thm:bands} may depend on the chosen losses.
A single atomic law can approximate shortfall simultaneously for
all tail masses and all losses bounded by one with Lipschitz
constant at most one in Euclidean distance. For each $\sigma\in\widehat D_n$ and positive
integer $h$, there exists $\tau\in\widehat D_n$ on at most $d_n+h^d$
atoms with
\[
 \sup_{L,\,0<q\le1}|H_q(\sigma)-H_q(\tau)|\le 2\sqrt d/h .
\]
Divide each axis into $h$ equal intervals. On the disjoint union of
the closed cells, assign boundary points measurably to one incident
cell. Match the $d_n$ tests and all but one cell mass by
Carath\'eodory's theorem. Couple the laws within each cell and
forget the labels. The loss difference is bounded by the cell
diameter, which gives the claim by monotonicity and translation
equivariance using unrestricted strikes.

For $\mathcal F$ nonempty and $q\ge q_0>0$, the profiles
$(L,q)\mapsto H_q(\tau)$ of all such atomic laws converge as a set
almost surely to the profiles of $\mathcal F$ in the Hausdorff
distance induced by the uniform norm
as $h,n$ and all prefix lengths diverge. The cell bound gives one
direction. For the other, the bounded equicontinuous hinge family
has finite uniform nets, so weak convergence implies uniform
convergence of hinge expectations. Use $1/q\le1/q_0$ and repeat
the subsequence argument. The cell bound controls only the atomic
approximation error.

\section{Identification for linear portfolios}\label{sec:local}
Even if two laws give a portfolio the same quantile, they may
disagree about the mean loss above it. To determine when this
can happen, we allow observations of linear projections, including
all coordinate pairs as a special case. Let the law of $AX$ be
given separately for each member of a nonempty, possibly infinite
family of linear maps.
We may also know the expectations of finitely many polynomials.
An admissible density meets these constraints and \eqref{eq:tilt}
on the cube. Suppose at least one exists. Put
\[
 D=\bigcup_A\operatorname{range}(A^\top),\qquad
 L(x)=w^\top x,\qquad w\ne0 .
\]
Each $v\in D$ gives a loss $v^\top X$ whose law can be read from
one report. Allow all real strikes in \eqref{eq:shortfall}.
The interior of $\{f>0\}$ is convex and carries full mass since
the positive set is full dimensional with null boundary.
Inside, $f$ is positive and continuous by log-concavity. We set
$f$ to zero elsewhere.
Thus $L$ has no atoms and gives positive mass to every open
subinterval of its range on the interior. For $0<q<1$ there is a
unique cutoff $t$ with $\Prob_f(L>t)=q$, and its plane
$T=\{L=t\}$ meets the interior. At this cutoff
\eqref{eq:shortfall} gives $H_q(f)=t+q^{-1}\E_f[(L-t)_+]$.

\subsection{A criterion based on the observed projections}
Call a point \emph{strict} if on some open ball about it inside
$\{f>0\}$ there is a $\delta>0$ for which
$\log f(x)+(\kappa+\delta)\|x\|_2^2/2$ is concave on the ball.
For a $C^2$ log density this amounts to
$-\nabla^2\log f\succ\kappa I$ at the point.
A \emph{separator} of $w$ is a homogeneous polynomial $P$ vanishing
on $D$ with $P(w)\ne0$.

The projection argument of Cuesta-Albertos, Fraiman, and Ransford
\cite{cuesta} uses homogeneous polynomials to establish uniqueness
from projected laws. For the converse at a single tail mass, we
use the differential operators of Lin and Pinkus \cite{linpinkus}.
We choose the perturbation so that it preserves the reports,
curvature bound and cutoff while moving the tail mean in either
direction.

\begin{theorem}\label{thm:local}
Fix $0<q<1$. The following conditions concern the entire
admissible class, in which the cutoffs may differ.
\begin{enumerate}
\item There is no separator of $w$.
\item All admissible densities give $L$ the same law.
\item All admissible densities give $L$ the same expected shortfall at $q$.
\end{enumerate}
Each condition implies the next. If one admissible $f$ has a
strict point on its cutoff plane, the three are equivalent. In
that case, if a separator exists, an open interval about $H_q(f)$
is attainable with the same cutoff and all observations unchanged.
\end{theorem}

\paragraph{Pairwise observations}
Let the observed maps be the projections onto all coordinate
pairs. If one admissible density has a strict point on its cutoff
plane, \cref{thm:local} implies that the pairs identify $H_q$ if
and only if at most two weights are nonzero. In that case one
pair determines the entire loss distribution. Otherwise choose
three nonzero weights $w_i,w_j,w_k$. The polynomial $v_i v_j v_k$
vanishes on every two-dimensional coordinate subspace but is
nonzero at $w$.

More generally, for finitely many maps the first condition means
$w\in D$. Indeed, if $w\notin D$, choose for each $A$ a
$v_A\in\ker A$ with $v_A^\top w\ne0$. Then $\prod_A(v_A^\top x)$
separates $w$.

\begin{lemma}\label{lem:slack}
If $h$ is smooth with zero integral and compact support in a ball
of strict curvature, then $f+\epsilon h$ has the same positive set
and curvature at least $\kappa$ for all sufficiently small $|\epsilon|$.
\end{lemma}
\begin{proof}
On a smaller closed concentric ball containing $\supp h$ in its
interior, $g=\log f$ is bounded and Lipschitz by concavity. For
$v$ in its range and $x$ in this ball, write
\[
 G(v,x)=\log(e^v+\epsilon h(x))=v+\log(1+\epsilon e^{-v}h(x)).
\]
For small $|\epsilon|$ both arguments are uniformly positive.
Differentiation gives $G_v\ge1-C|\epsilon|>0$ and
$\|\nabla^2G\|\le C|\epsilon|$ in the joint variables. Let
$z=(x+y)/2$ and $a=(g(x)+g(y))/2$. Then
$g(z)-a\ge(\kappa+\delta)\|x-y\|_2^2/8$. Bound
$G(g(z),z)-G(a,z)$ using $G_v$ and apply Taylor's inequality at
$(a,z)$ to $(g(x),x)$ and $(g(y),y)$. The midpoint surplus of
$\log(f+\epsilon h)$ is at least
\[
 \big[(1-C|\epsilon|)(\kappa+\delta)
      -C|\epsilon|(1+\operatorname{Lip}(g)^2)\big]\|x-y\|_2^2/8 .
\]
For small $|\epsilon|$ the bracket exceeds $\kappa$. Continuity
extends midpoint concavity of the tilted log density to all
convex weights. Elsewhere the density is locally unchanged.
Local concavity on the positive set implies concavity along each
segment there. Indeed a fine enough subdivision puts each adjacent
triple in a concave neighborhood, so successive slopes decrease.
Extension by zero and $\int h=0$ complete the proof.
\end{proof}

\begin{proof}[Proof of \cref{thm:local}]
For two admissible laws the difference of their $k$th moments of
$v^\top X$ is homogeneous in $v$ and vanishes on $D$.
Without a separator it vanishes at $w$ for every $k$. Polynomial
approximation on a compact interval determines the law and hence
the shortfall.

Now assume the strict point exists. Given a separator $P(v)$,
multiply by a power of $w^\top v$ so its degree $m$ is at least
two and exceeds every specified moment degree. Following Lin and
Pinkus \cite[pp.~298--300]{linpinkus}, use a differential operator
$P(\partial)$, replacing each variable by its partial
derivative. Center a ball of strict curvature at the given point
on $T$. Take a smooth nonnegative bump $\chi$ supported compactly
in the ball, positive at its center and even about it. Put
\[
 u=L-t,\qquad \phi=u^{m-2}\chi,\qquad h=P(\partial)\phi .
\]
Integration by parts gives zero against every polynomial of degree
below $m$. For any smooth compactly supported test $b$ on the
codomain of $A$,
\[
 \int b(Ax)h(x)\dd x
 =(-1)^m\int\phi(x)[P(A^\top\partial)b](Ax)\dd x=0,
\]
since $P(A^\top v)$ vanishes identically. Smooth tests determine
finite measures, so every observed pushforward of $h$ vanishes.
By \cref{lem:slack} small perturbations of either sign are
admissible. Reflection in the center multiplies $\phi$ by
$(-1)^{m-2}$ and leaves $h$ even. Its two half-space integrals
therefore agree and sum to zero, preserving the cutoff.

For each monomial integrate by parts twice on $u>0$. The first
boundary term vanishes since $u=0$ on $T$. The second uses outward
normal $-w/\|w\|_2$ and gives
\[
 \int u_+\,\partial_{i_1}\cdots\partial_{i_m}\phi\dd x
 =\frac{w_{i_1}w_{i_2}}{\|w\|_2}
    \int_T\partial_{i_3}\cdots\partial_{i_m}\phi\dd S .
\]
On $T$ only terms differentiating all $m-2$ factors of $u$ survive.
By linearity and the fixed cutoff, with $\dd S$ surface measure,
\begin{equation}\label{eq:bump}
 H_q(f+\epsilon h)-H_q(f)
 =\frac{\epsilon(m-2)!P(w)}{q\|w\|_2}\int_T\chi\dd S .
\end{equation}
The slope is nonzero, proving the converse and the interval assertion.
\end{proof}

The path $f+\epsilon h$ has score $g_*=h/f$ at zero, set to zero
where $f=0$. It is bounded since $f$ has a positive minimum on
$\supp h$. The vanishing pushforwards give $\E_f[g_*\mid AX]=0$
for every report. Yet for $z_t=(L-t)_+/q$, the nonzero slope in
\eqref{eq:bump} equals $\E_f[g_*(z_t-\E_f z_t)]$. Thus sums of
square-integrable functions of the separate reports cannot approximate
the centered excess in $L^2(f)$.

\begin{corollary}\label{cor:saturation}
If $w$ has a separator and $f$ attains either extreme of $H_q$,
no point of $T\cap\{f>0\}$ is strict. At each such point where
$\log f$ is $C^2$ in a neighborhood,
$\lambda_{\min}(-\nabla^2\log f)=\kappa$.
\end{corollary}
\begin{proof}
A strict point would allow changes in both directions by
\eqref{eq:bump}. A strict eigenvalue gap would persist locally by continuity.
\end{proof}

\subsection{When curvature determines the joint law}
In dimension three, a truncated Gaussian margin at the curvature
bound can make the pairs sufficient even when every weight is
nonzero and a separator exists. For equality in the Pr\'ekopa--Leindler
inequality see Dubuc~\cite{dubuc}.

\begin{theorem}\label{thm:flat}
Let $X$ have an admissible density at curvature $\kappa>0$.
If $X_i$ has density $c e^{-\kappa x^2/2}$ on $[-1,1]$, then
$X_i$ is independent of the remaining vector.
In dimension three the law of the other pair thus determines the
full law.
\end{theorem}
\begin{proof}
For any unit projection $Y$ of the remaining coordinates, the density
$p(x,y)$ of $(X_i,Y)$ inherits the curvature. In orthogonal coordinates
$(x,y,z)$, integrate the tilted density times $e^{-\kappa\|z\|_2^2/2}$
over $z$ and apply Pr\'ekopa's theorem \cite{prekopa}.
Likewise $a(x)=e^{\kappa x^2/2}\int p(x,y)\dd y$ is log-concave,
hence constant on $(-1,1)$ since it equals a positive constant
almost everywhere there. For $x,x'$ in this interval and
$b=(x+x')/2$, the normalized slices $p_x$ thus satisfy
\[
 p_b((y+y')/2)\ge
 \sqrt{p_x(y)p_{x'}(y')}\, e^{\kappa(y-y')^2/8}.
\]
Put $y=Q_x(s)$ and $y'=Q_{x'}(s)$ for the increasing slice quantiles.
Their derivatives on $(0,1)$ are reciprocal to the densities by
positivity and continuity inside each slice. Multiply by the derivative
of the average quantile and integrate on $[\epsilon,1-\epsilon]$.
The left integral is at most one by substitution. The average
derivative dominates the geometric mean, so monotone convergence gives
\[
 1\ge \int_0^1\exp\!\left(\frac{\kappa}{8}
       |Q_x(s)-Q_{x'}(s)|^2\right)\dd s .
\]
Hence the conditional laws agree. Intersect the full-measure sets
of $x$ where the conditional and unconditional laws agree over a
countable dense set of unit projections. Continuity of characteristic
functions gives independence of the remaining vector.
\end{proof}

\section{Estimation from complete and partial observations}\label{sec:sample}

Each row reports all or part of an independent draw from a common
law $P$ on $[-1,1]^d$, with $d\ge3$ fixed. Observing $(X_1,X_2)$
in one row and $(X_2,X_3)$ in another gives two draws of $X_2$
and no draw of the triple.

Choose the coordinates to report before each draw.
If each row reports at most two coordinates, two laws with the same
pair distributions give the same data law. Integrating the triangle
inequality against this common law shows that for any estimator
the larger expected absolute error is at least half the gap
between the shortfalls.

We first fix the number of complete rows, then compare plans of
equal cost in \cref{sec:design}.

\subsection{Estimation near independence}
Let $[d]=\{1,\ldots,d\}$ index the coordinates. For each nonempty
$A\subseteq [d]$, observe $n_A$ rows reporting exactly $X_A$.
Fix all reporting patterns in advance, with
$n_{[d]}=n\to\infty$ and $n_A/n\to\lambda_A\in[0,\infty]$.
For nonempty $B$, the number of rows containing all coordinates in
$B$ is $N_B=\sum_{A\supseteq B}n_A$. Put $d_B=\lim N_B/n$.

Fix $\kappa\ge0$. Center the model at a product law $P_0$ with density
$f_0(x)=\prod_i g_i(x_i)$. Each $g_i$ is positive and $C^2$ on
$[-1,1]$, with $-(\log g_i)''\ge\kappa+\eta$ on $(-1,1)$ for some
common $\eta>0$. Allow any $P$ of curvature at least $\kappa$.
With \emph{sampled margins} all margins are unknown and may vary.
Then $\mathcal B$ is the set of nonempty subsets of $[d]$.
With \emph{exact pairs} we know the pair laws, which are fixed at
their center values, and take $\mathcal B=\{B\subseteq [d]:|B|\ge3\}$.

Take $L=w^\top X$ with $\|w\|_1=1$ and every $w_i\ne0$.
Write $Pu$ for expectation. For fixed $0<q<1$ set
$z_t=(L-t)_+/q$ and let $t_0$ minimize $t+P_0 z_t$.
The influence function $\psi=z_{t_0}-P_0z_{t_0}$ has product
analysis-of-variance components
\[
 \psi_B=\sum_{U\subseteq B}(-1)^{|B|-|U|}h_U,\qquad
 h_U(x_U)=\E_0[z_{t_0}(x_U,X_{-U})].
\]
Here $-U=[d]\setminus U$ and $B\ne\varnothing$.
Inclusion--exclusion gives $\sum_{B\ne\varnothing}\psi_B=\psi$.
Integrating out any active coordinate cancels the terms of $\psi_B$
in pairs. Thus $\E_0[\psi_B\mid X_A]=\ind_{\{B\subseteq A\}}\psi_B$
and the components are orthogonal.

Restrict the chosen model to $\mathcal P_n(C)$, the laws at total
variation distance $\delta=\sup_E|P(E)-P_0(E)|\le C/\sqrt n$.
Let $R_n(C)$ be the infimum over estimators of the supremum over
this class of $n\E_P[(\widehat H-H_q(P))^2]$.

\begin{theorem}\label{thm:eff}
In both experiments,
\[
 \lim_{C\to\infty}\liminf_n R_n(C)
 =\lim_{C\to\infty}\limsup_n R_n(C)
 =V:=\sum_{B\in\mathcal B}\frac{P_0\psi_B^2}{d_B}>0,
 \qquad 1/\infty=0.
\]
Use the pooled estimator $T_0$ below with exact pairs and the
two-fold estimator \eqref{eq:twofold} with sampled margins.
For either estimator $\widehat H$ and each fixed $C$,
$n\E_P[(\widehat H-H_q(P))^2]$ converges to $V$ uniformly over
$\mathcal P_n(C)$. Along every sequence $P\in\mathcal P_n(C)$,
$\sqrt n(\widehat H-H_q(P))$ converges in law to $N(0,V)$.
\end{theorem}

Exact pair laws remove the terms of orders one and two,
as do samples of every pair growing faster than $n$. In either
case the full interaction contributes $P_0\psi_{[d]}^2/n$ to the
leading mean squared error, irrespective of the partial sample
sizes. When $d>3$, larger subsets can reduce intermediate terms.

For a single partial sample on $A$ with unknown margins and
$0<\lambda_A<\infty$, the formula reduces to
\[
 V=\Var_0(\psi)
 -\frac{\lambda_A}{1+\lambda_A}\Var_0(\E_0[\psi\mid X_A]).
\]
The coefficient is the limiting share of rows reporting only $X_A$,
as in Xu, Witten, and Shojaie \cite[arXiv v2, Theorem~4.1, (25)]{xu}.
For $\lambda_A=\infty$ it is one, as in their known-marginal bound
\cite[arXiv v2, Theorem~3.1, (5)]{xu}.

\subsection{Construction of the estimators and proof of the risk bound}
Let $\bar P_B$ average over all rows containing $B$. At a known
center we can pool the observations of each component to form
\[
 T_0=H_q(P_0)+\sum_{B\in\mathcal B}\bar P_B\psi_B .
\]
Exact pairs determine the univariate margins and hence their product
$P_0$, so we can compute $T_0$ directly. With sampled margins
$T_0$ is an oracle. For finite positive partial sample ratios,
the limiting pooling weights at a fixed cutoff are Berrett's
\cite[Proposition~7, (8)]{berrett}.

For sampled margins, split the rows of each pattern into two equal
folds before seeing the data, dropping one prespecified row for each
odd count. All limiting ratios are unchanged. In this construction
$n$ denotes the retained complete count, asymptotically equivalent
to the original. Write
$\bar P_{B,f}$ for the pooled average within fold $f$. On the $m=n/2$
complete rows $I_{-f}$ in the opposite fold, compute an empirical cutoff
$\hat t_{-f}$ and form $\hat\psi_{B,-f}$ by replacing $h_U$ above by
\[
 \hat h_{U,-f}(x_U)=\frac1{qm}\sum_{r\in I_{-f}}
 \Big(\sum_{i\in U}w_ix_i+\sum_{k\notin U}w_kX_{rk}-\hat t_{-f}\Big)_+ .
\]
For each fitted component, subtract its complete-row average from
its pooled average in fold $f$. Adding the mean correction across
folds to the empirical shortfall on all retained complete rows gives
\begin{equation}\label{eq:twofold}
 \widehat H=\min_t J_n(t)+\frac12\sum_{f=1}^2
 \sum_{\varnothing\ne B\subsetneq [d]}
 (\bar P_{B,f}-\bar P_{[d],f})\hat\psi_{B,-f},
 \qquad J_n(t)=t+\bar P_{[d]}z_t .
\end{equation}
Each difference has mean zero conditional on its training fold.

\begin{proof}[Proof of \cref{thm:eff}]
By convolution the loss under $P_0$ has a bounded continuous density,
positive on $(-1,1)$. Passing to $P$ changes the distribution function
by at most $\delta$, so a minimizing quantile $t_P$ satisfies
$|t_P-t_0|=O(\delta)$.
Since $J'_P(t)=1-P(L>t)/q=O(|t-t_0|+\delta)$, integration gives
$H_q(P)=J_P(t_0)+O(\delta^2)=H_q(P_0)+P\psi+O(\delta^2)$.

\emph{Risk of the pooled estimator.}
With exact pairs the omitted components have zero $P$-means.
In both experiments $\E_P T_0=J_P(t_0)$. The averages for $B$
and $B'$ share exactly $N_{B\cup B'}$ rows, so
\[
 n\Var_P(T_0)=\sum_{B,B'\in\mathcal B}
 \frac{nN_{B\cup B'}}{N_B N_{B'}}\operatorname{Cov}_P(\psi_B,\psi_{B'}).
\]
The coefficients are at most one and on the diagonal tend to $1/d_B$.
Boundedness and orthogonality at $P_0$ give uniform convergence to $V$.

\emph{Estimating the cutoff and components.}
Consider \eqref{eq:twofold} with sampled margins.
Replacing the minimum by $J_n(t_0)$ and the fitted components by
$\psi_B$ gives exactly $T_0$ on the retained data.
We bound both replacements uniformly for fixed $C$. For an empirical
cutoff $\hat t$ on $m$ or $n$ complete rows, a deviation exceeding $s$
requires a distribution function error of order at least $s$ at
$t_0-s$ or $t_0+s$ for small $s$ above a constant times $\delta$.
Hoeffding's inequality bounds this probability by $2e^{-cns^2}$
for some $c>0$. Use the endpoint bound for larger $s$ and integrate
against $4s^3$ to obtain $\E_P|\hat t-t_0|^4=O(n^{-2})$.
For the full empirical cutoff, convexity gives
\[
 0\le J_n(t_0)-J_n(\hat t)\le
 |\hat t-t_0|\,|1-\bar P_{[d]}\ind_{\{L>t_0\}}/q|.
\]
The second factor is also $O(n^{-1/2})$ in $L^4$ by the binomial
bound and the total variation radius.

The omitted sum in $\hat h_{U,-f}$ is independent of $X_U$ under
$P_0$. At each argument its empirical distribution function differs
from the center one by at most $\delta+1/(2\sqrt m)$ in $L^2(P)$
by binomial variance. Integrate the absolute error over the range
of this sum to bound the hinge error uniformly in $x_U$. Minkowski's
inequality and the cutoff bound give
\[
 q\big(\E_P\|\hat h_{U,-f}-h_U\|_\infty^2\big)^{1/2}
 \le \|\hat t_{-f}-t_0\|_2+
 2\|w_{-U}\|_1\big(\delta+1/(2\sqrt m)\big).
\]
Hence
$\E_P\|\hat\psi_{B,-f}-\psi_B\|_\infty^2=O(n^{-1})$.
Given the training fold, write $e=\hat\psi_{B,-f}-\psi_B$ and
let $M_B$ count the retained rows containing $B$ in fold $f$.
The $m$ complete rows belong to this pool, so the conditional
variance of $(\bar P_{B,f}-\bar P_{[d],f})e$ is exactly
$(1/m-1/M_B)\Var_P(e)$, even when $M_B=m$. Its conditional
mean is zero. The triangle inequality across components and folds
now gives $\|\widehat H-T_0\|_{L^2(P)}=O(n^{-1})$.

\emph{Positive variance and the normal limit.}
Apply \eqref{eq:bump} at $f_0$ to all proper coordinate projections.
The polynomial $\prod_i v_i$ vanishes on their row spaces but not
at $w$. Thus the bounded score $g_*=h/f_0$ preserves the cutoff
and has zero conditional mean given any proper subset, yet
$P_0(\psi_{[d]}g_*)=P_0(\psi g_*)=\int z_{t_0}h\dd x\ne0$.
Since $d_{[d]}=1$, $V\ge P_0\psi_{[d]}^2>0$. Each centered independent row in
$\sqrt n T_0$ contributes $O(n^{-1/2})$, so the Lindeberg condition
holds. The variance limit, negligible bias and replacement bound
give both assertions on the estimator.

\emph{Lower bound.}
Let $h_*=\sum_{B\in\mathcal B:d_B<\infty}\psi_B/d_B$
and $H_Ah=\E_0[h\mid X_A]$. Approximate each retained component
uniformly by polynomials in its active coordinates, possible by
continuity. Center each polynomial in each active coordinate by
subtracting its integral against that margin. These bounded linear
operations fix the component and preserve convergence. The resulting
polynomial approximants $h$ to $h_*$ have mean zero and $H_Ah=0$
whenever $\lambda_A=\infty$, since no such $A$ contains a retained $B$.
For exact pairs this also holds for every $|A|\le2$.

Fix such an $h$ and perturb $f_0$ by the factor $1+ah/\sqrt n$ for
$|a|\le M$. For large $n$ this factor is positive on the cube.
The log Hessian changes by $O_{h,M}(n^{-1/2})$ uniformly in operator
norm inside the cube. The slack $\eta$ preserves the curvature bound,
extending to the boundary by continuity. Each observed density changes by the factor
$1+aH_Ah/\sqrt n$. Thus the alternatives belong to $\mathcal P_n(C)$
for $C\ge MP_0|h|/2$. Uniformly in $a$ the Fisher information tends to
\[
 I(h)=\sum_{A:\lambda_A<\infty}\lambda_A\|H_A h\|_2^2 ,
\]
since the summands before taking limits are
$(n_A/n)P_0[(H_Ah)^2/(1+aH_Ah/\sqrt n)]$ and omitted scores vanish.
The target centered at $H_q(P_0)$ and scaled by $\sqrt n$ equals
$ab+o(1)$ with $b=P_0(\psi h)$.

For the van Trees bound, give $a/M$ density $15(1-u^2)^2/16$ on $[-1,1]$, so the prior
information for $a$ is $10/M^2$. Clip the original estimator to
$[-1,1]$ without increasing risk. For its centered, scaled version
$Z$, integration by parts in $a$ gives expectation $b$ for the
product of $Z-ab$ and the joint data and prior score. The prior vanishes
at both endpoints. Since the data score has mean zero given $a$,
the joint score has second moment $I(h)+10/M^2+o(1)$. By
Cauchy--Schwarz the joint $L^2$ norm of $Z-ab$ is at least
$|b|/\sqrt{I(h)+10/M^2+o(1)}$. Replacing $ab$
by the scaled target costs $o(1)$ in this bound by the triangle
inequality, uniformly in the estimator. The supremum risk
dominates the prior average. Take the lower limit in $n$, then
let $C\to\infty$ and $M\to\infty$ in that order. Finally let
$h$ tend to $h_*$. Conditional expectations are contractions.
By orthogonality each retained $B$ contributes
$\sum_{A\supseteq B}\lambda_A P_0\psi_B^2/d_B^2=P_0\psi_B^2/d_B$
to $I(h_*)$. Thus $P_0(\psi h_*)=I(h_*)=V$.
\end{proof}

Without curvature slack, exact pairs can determine the joint law
in dimension three and leave zero risk (\cref{thm:flat}).

\subsection{Choosing observations at a fixed cost}\label{sec:design}

With sampled margins, allocate the budget $T$ before observing any
losses. A complete row costs one unit. A row reporting only $X_A$
costs $c_A>0$ for each available nonempty proper subset $A$.
As $T\to\infty$, let $c_A n_A/T\to s_A$ with
$s=\sum_A s_A<1$. Spend the balance on complete rows. Write
$V_0=\Var_0(\psi)$ for the complete-only variance in \cref{thm:eff}.

\begin{corollary}\label{cor:design}
The limiting local minimax risk scaled by $T$ is
\[
 F((s_A))=\sum_{B\ne\varnothing}
 \frac{P_0\psi_B^2}{1-s+\sum_{A\supseteq B}s_A/c_A}.
\]
Some allocation improves on complete rows alone if and only if
some available $A$ satisfies
\[
 c_A < \frac{\Var_0(\E_0[\psi\mid X_A])}{V_0}.
\]
\end{corollary}

\begin{proof}
Use the same total variation radius $C/\sqrt T$ for all designs.
Since $n/T\to1-s>0$, this rescales $C$ in \cref{thm:eff} by an
asymptotically constant factor, immaterial as $C\to\infty$.
Multiplying the risk there by $T/n$ replaces $d_B$ by $\lim N_B/T$,
giving the stated formula. The denominators are positive and affine,
so $F$ is convex. At zero the derivative in direction $A$ is
\[
 V_0-\frac{1}{c_A}\sum_{\varnothing\ne B\subseteq A} P_0\psi_B^2
 =V_0-\frac{1}{c_A}\Var_0(\E_0[\psi\mid X_A])
\]
by orthogonality. A negative derivative gives an improving direction.
If all are nonnegative, convexity rules out improvement.
\end{proof}

The threshold is the normalized closed Sobol' index \cite{sobol},
the fraction of the variance of $(L-t_0)_+$ explained by $X_A$.
Given $P_0$, we can compute every $\psi_B$ with $B\subseteq A$
from $X_A$. By orthogonality, omitting zero-variance terms gives
a diagonal case of the grouped allocation problem of Schaden
and Ullmann \cite{schaden}.

The optimal shares depend on $P_0$. For each fixed design,
the estimator \eqref{eq:twofold} fits the components on complete
rows and attains $F$ by \cref{thm:eff}. Choosing purchases
adaptively would require a separate argument.

\paragraph{A vanishing share of complete observations}
If $n=o(T)$, the minimax risk scaled by $T$ diverges in the same
iterated limits. Use the bounded score $g_*$ from the proof of
\cref{thm:eff}
and the two densities $f_0(1\pm a g_*/\sqrt T)$ for fixed $a>0$.
For large $T$ they obey the curvature bound and for large enough
$C$ they are inside the neighborhood. They leave every proper
marginal unchanged. The chi-squared divergence of either data law
from the center is $(1+a^2P_0 g_*^2/T)^n-1\to0$. Thus the two data
laws have overlap tending to one by Cauchy--Schwarz. The targets
centered at $H_q(P_0)$ and scaled by $\sqrt T$ are
$\pm aP_0(\psi g_*)$ by \eqref{eq:bump}. On the common part of
the data laws, the average squared error for these scaled targets
is at least $a^2[P_0(\psi g_*)]^2$ pointwise. This bound grows
without limit as $a$ increases.

\begin{corollary}\label{cor:balanced}
Suppose $d=3$, the $g_i$ coincide, $w_i=1/3$ and only pairs are
available as partial rows, each at price $c$. By symmetry write
$v_k=P_0\psi_B^2$ for $|B|=k$, so $V_0=3v_1+3v_2+v_3$. At fixed $s$,
dividing pair expenditure equally minimizes $F$, with value
\[
 F_c(s)=\frac{3v_1}{1-s+2s/(3c)}
        +\frac{3v_2}{1-s+s/(3c)}+\frac{v_3}{1-s}.
\]
Some $s>0$ improves on $s=0$ exactly when $c<c_*=(2v_1+v_2)/V_0$.
\end{corollary}
\begin{proof}
Averaging the shares over permutations cannot increase the convex
symmetric objective. Each coordinate occurs in two pairs and each
pair in one partial sample. Apply \cref{cor:design}.
\end{proof}

Since $v_3>0$, $F_c$ is strictly convex and diverges at 1.
Pricing the pair by the variance it explains in $L$ itself would
give $2/3$ regardless of the tail level.

\section{Shortfall under a three-way interaction}\label{sec:witnesses}

We now vary a three-way interaction while keeping the coordinates
pairwise independent. Take $K=[-1,1]^3$, $S=X_1+X_2+X_3$,
$L=S/3$ and $\kappa=1/3$. Fix each pair density at $g\otimes g$,
where $g(x)=3(2-x^2)/10$ on $[-1,1]$
and zero elsewhere. We adapt the trivariate Sarmanov form in
Abdallah and Wang \cite[eq.~(4)]{sarmanov} by taking the centered
kernels $\psi_i(x)=x$ and setting all three pair coefficients to zero.
The resulting family
\[
 f_\theta(x,y,z)=f_0(x,y,z)(1+\theta p),\qquad
 f_0(x,y,z)=g(x)g(y)g(z),\qquad p=xyz
\]
preserves all three pair laws, since $\int xg(x)\dd x=0$.
Each coordinate has second moment $7/25$.
The positive octant distinguishes the joint laws. Indeed
$\int_0^1 xg(x)\dd x=9/40$, so
\begin{equation}\label{eq:octant}
 \Prob_\theta(X_1>0,X_2>0,X_3>0)=1/8+\theta(9/40)^3 .
\end{equation}

\begin{proposition}\label{prop:sarmanov}
The density $f_\theta$ is admissible exactly when $|\theta|\le2/3$.
Throughout this range, $-\nabla^2\log f_\theta\succ I/3$ on the open cube.
For $0<q<1/6$, $H_q(f_\theta)$ is continuous and strictly increasing
in $\theta$. Thus the sharp range within this family is the interval
between the values at $-2/3$ and $2/3$.
\end{proposition}

\begin{proof}
At $(0,0,z)$, $|z|<1$, the leading two-by-two block of the log
Hessian has diagonal $-1$ and off-diagonal $\theta z$. Its largest
eigenvalue is $-1+|\theta z|$, forcing $|\theta|\le2/3$ as $z\to1$.
The test is independent of the density version. The tilt $Wf_\theta$
is positive on an open ball about the point. Any log-concave version
is positive almost everywhere there, hence everywhere on the ball by
convexity of its positive set. Continuity then forces agreement.

Conversely put $r=1+\theta p\ge1/3$ and $a(u)=1+2u^2$.
Dropping the positive semidefinite gradient term gives
\[
 \tfrac32 r(-\nabla^2\log f_\theta-I/3)
 \succeq B:=r\,\operatorname{diag}(a(x),a(y),a(z))
             -\tfrac32\theta\nabla^2p .
\]
Indeed for $t=x^2$ the diagonal estimate is
\[
 \tfrac32\left(\frac{2(2+t)}{(2-t)^2}-\tfrac13\right)-(1+2t)
 =\frac{t+13t^2/2-2t^3}{(2-t)^2}\ge0.
\]
By affinity it suffices to check $B\succ0$ at $\theta=\pm2/3$.
Set $(u,v,w)=(|x|,|y|,|z|)$, $s=\operatorname{sign}(\theta p)$
(either sign at zero) and $d=3+2suvw$. The first diagonal entry is
positive. The second leading minor is $r^2a(u)a(v)-w^2\ge1-w^2>0$
since $a(u)a(v)\ge(1+2uv)^2$ and $(1-2uv/3)(1+2uv)\ge1$. Finally
\[
 27\det B=d^3a(u)a(v)a(w)-9d\sum_{\rm cyc}u^2a(u)-54suvw .
\]
Substitute $u=U/(1+U)$ and likewise for $v,w$ with variables $V,Z$.
Multiply by $[(1+U)(1+V)(1+Z)]^5$. The constant term is $27$. To check the
$6^3$ coefficients, replace each factor $u^j$ in an expanded monomial
by $\binom{5-j}{i-j}$ for the coefficient of $U^i$, zero if $i<j$,
and do the same in the other coordinates. For $s=1$ this gives
$207$ positive coefficients and nine zeros. For $s=-1$ the only
negative entries are $-54$ at permutations of $(1,1,5)$. Together
with $135$ at permutations of $(0,2,5)$ these give the cyclic sum
of $27Z^5[4U^2+4V^2+(U-V)^2]$. Thus the determinant is positive.
Sylvester's criterion proves strict curvature. The tilted density
is log-concave up to the boundary by continuity, and remains so
on extension by zero.

At sum strike $0<t<3$, the slope of $\E_\theta(S-t)_+$ in $\theta$
is $C(t)=\E_0[p(S-t)_+]$. Under $f_0$, conditional on magnitudes
$a,b,c$, the signs are independent and fair. Summing over signs gives
the conditional slope $abc[h(a-t)-h(a+t)]/8$, where
\[
 h(v)=\sum_{i,j=\pm1}ij(v+ib+jc)_+
     =(b+c-|v|)_+-(|b-c|-|v|)_+ .
\]
This slope is nonnegative since $h$ is nonincreasing in $|v|$,
and is positive near $a=b=c=1$. Hence $C(t)>0$.
As $\Prob_\theta(S>0)\ge\Prob_0(S>0)/3=1/6$, the minimizing sum
strike $t_2$ at $\theta_2$ lies in $(0,3)$ for $q<1/6$.
For $\theta_1<\theta_2$ use the same strike at $\theta_1$ to get
\[
 H_q(f_{\theta_2})-H_q(f_{\theta_1})
 \ge(\theta_2-\theta_1)C(t_2)/(3q)>0 .
\]
Continuity follows by minimizing a jointly continuous function
over $[-3,3]$.
\end{proof}

For $0<q<1/6$ both endpoints of the family range lie in the
interior of $\mathcal A_q$. Each cutoff plane meets the open cube, where curvature
is strict, and $v_1v_2v_3$ separates the loss direction from the
coordinate planes. Thus \cref{thm:local} applies at both extrema.

\subsection{A polynomial formula for the upper tail}
For $1\le t\le3$ write $b=3-t$ and
$T_j(t)=\E_\theta[\ind_{\{S>t\}}(S-t)^j]$, $j=0,1$.
The deficits $u_i=1-X_i$ satisfy $\sum_i u_i<b$ on the tail.
Since $b\le2$ this simplex fits inside $[0,2]^3$. Integrating
one coordinate at a time by the beta integral gives
\[
 \int_{u_i\ge0,\,\sum_i u_i<b}
 (b-\textstyle\sum_i u_i)^j u^\alpha\dd u
 =\frac{j!\prod_i\alpha_i!}{(3+j+|\alpha|)!}b^{3+j+|\alpha|}.
\]
The two factors $10g(1-u)/3$ and $(1-u)10g(1-u)/3$ are
$1+2u-u^2$ and $1+u-3u^2+u^3$. Multiplying each coefficient
by the factorial of its degree therefore gives
\begin{equation}\label{eq:sumtail}
 T_j(t)=\frac{27}{1000}\sum_{d=0}^{9}\frac{b^{3+j+d}}{(3+j+d)!}
 [v^d]\big[(1+2v-2v^2)^3+\theta(1+v-6v^2+6v^3)^3\big].
\end{equation}
If $1\le l<r\le3$ and $T_0(l)>q>T_0(r)$, the unique minimizing
sum strike lies in $(l,r)$ by positivity of the density. Since
$T_1$ decreases in $t$, we obtain
\begin{equation}\label{eq:shortfallbracket}
 \frac{l+T_1(r)/q}{3}
 \le H_q(f_\theta)\le\frac{r+T_1(l)/q}{3}.
\end{equation}

\subsection{Using pairs without reconstructing missing losses}\label{sec:crossfit}

The estimator treats the margins as unknown. We use $f_\theta$
to evaluate its error. At $\theta=0$, \cref{cor:balanced} applies
since $-(\log g)''\ge1$ gives the required curvature slack.
Buy $n$ complete rows and $rn$ extra rows of each pair at price
$c$ per pair, with fixed rational $r>0$ and both counts even.
Only complete rows enter the empirical tail mean. In fold $f$
let $\Delta_{ij,f}$ denote the average over the extra $ij$ rows
minus the average over complete rows. Put $a_1=r/(1+2r)$ and
$a_2=r/(1+r)$. The two-fold estimator \eqref{eq:twofold} becomes
\[
 \min_t J_n(t)+\frac12\sum_{f=1}^2\sum_{i<j}\Delta_{ij,f}
 \big[a_2\hat h_{ij,-f}+(a_1-a_2)(\hat h_{i,-f}+\hat h_{j,-f})\big].
\]
Indeed, a coordinate occurs in two extra samples and a pair in one.
Each extra sample thus has weight $a_1$ for each of its coordinates
and $a_2$ for its pair in the pooled averages. Inclusion--exclusion
gives the singleton coefficient $a_1-a_2$, and constants cancel.
With $m=n/2$ training rows, take the cutoff at descending rank
$\lceil mq\rceil$ unless $mq$ is integral, when we take the midpoint
of ranks $mq$ and $mq+1$. The correction leaves the bias of the
empirical shortfall on $n$ rows unchanged.

With fixed fits this correction uses the shared complete rows
and independent extra samples of
Gorodetsky et al.\ \cite[Definition~3.1]{gorodetsky}.
For a pair control $u$ their complete-row mean minus the pooled
mean is $-r\Delta_{ij,f}u/(1+r)$.
Einmahl and Peng \cite{einmahl} use estimating equations and a longer
auxiliary sample to reduce the variance of shortfall estimates.
Han et al.\ \cite[section~6.1.2]{han} estimate shortfall from fitted
distribution functions. Here the pair samples correct the empirical
shortfall directly.

\paragraph{Error away from independence}
Fix any $f_\theta$ in \cref{prop:sarmanov} and keep the estimator
unchanged. Write $t_\theta$ for the cutoff of $L$.
The corresponding sum strike is $3t_\theta$, so that
$Y=3(L-t_\theta)_+=(S-3t_\theta)_+$. Compute $m_A=\E_0[Y\mid X_A]$ under the
product law at this same cutoff. Put
\[
 D_{ij}=a_2m_{ij}+(a_1-a_2)(m_i+m_j),\qquad D=\sum_{i<j}D_{ij}.
\]
As $n$ grows, the ratio of mean squared error to that of empirical
shortfall using only complete draws at equal cost tends to
\begin{equation}\label{eq:achieved}
 R(\theta)=(1+3rc)
 \frac{\Var_\theta(Y-D)+(3/r)\Var_0(D_{12})}{\sigma_\theta^2},
 \qquad \sigma_\theta^2=\Var_\theta(Y).
\end{equation}

The bound $f_\theta/f_0\in[1/3,5/3]$ gives a loss density bounded
above and away from zero near the interior cutoff. The empirical
cutoff and shortfall bounds in the proof of \cref{thm:eff} apply
around $t_\theta$. For any singleton or pair $A$ the omitted sum
involves at most two coordinates and its law is unchanged. Hence
$\E_\theta\|3q\hat h_{A,-f}-m_A\|_\infty^2=O(n^{-1})$, even though
$m_A$ need not be the conditional mean under $f_\theta$. Substitution
costs $O(n^{-1})$ in root mean square by the conditional variance
bound there.

In these units the complete rows contribute a sample mean of $Y-D$
and each extra sample a mean of $D_{ij}$. Independence of samples
and exchangeability of coordinates give the numerator inside the
fraction after scaling variance by $n$. The common scale $3q$ cancels,
and the benchmark buys $n(1+3rc)$ complete observations up to rounding.
This calculation compares the two specified estimators. Optimality
near independence need not extend to other fixed laws.

\section{Risk and sampling decisions for three trading desks}\label{sec:application}

Consider three hypothetical trading desks over a common risk
horizon. A scenario produces normalized losses $X_1,X_2,X_3$
in $[-1,1]$, with gains recorded as negative losses. The desks
have equal exposures. Portfolio loss in millions of dollars is
$10L$, where $L=S/3$ and $S=X_1+X_2+X_3$. The risk manager asks
whether the mean loss in the worst $5\%$ of scenarios exceeds
\$6~million. This is the test $H_{0.05}>0.6$ in normalized units.
We also compare sampling plans of equal cost for estimating
95\% and 99\% CVaR.

\subsection{The risk limit with known pair distributions}\label{sec:cutoffs}
Suppose the reports give the exact pair densities $g\otimes g$,
where $g(x)=3(2-x^2)/10$ on $[-1,1]$, and the joint density has
curvature at least $1/3$. No report links all three losses to a single
scenario. In the Sarmanov family of \cref{sec:witnesses}, changing
$\theta$ preserves all three reports and the portfolio variance.
At $\theta=0$ the three losses are jointly independent.

For any two desks the probability that both lose is $1/4$.
The probability of losses on all three desks in the same scenario
varies with $\theta$ by \eqref{eq:octant}. Over the admissible
Sarmanov family, 95\% CVaR ranges from approximately \$5.916~million
to \$6.317~million. The limit lies inside this range.

\begin{table}[!hbp]
\caption{Cutoff and shortfall bounds at the family extrema, near the
95\% risk limit and at independence. The cutoff of $S$ lies between
$k/2^{41}$ and $(k+1)/2^{41}$. The shortfall of $L$ lies between
$h$ and $h+10^{-10}$.}
\label{tab:sarmanov}
\centering
\begin{tabular}{@{}ccrr@{}}
\toprule
$q$ & $\theta$ & $k$ & $h$\\
\midrule
$0.05$ & $-2/3$ & 3233283040905 & 0.5915953800\\
       & $-0.406502$ & 3272500601292 & 0.5999999946\\
       & $-0.406501$ & 3272500753652 & 0.6000000264\\
       & $0$ & 3335341746741 & 0.6125820571\\
       & $ 2/3$ & 3441336258905 & 0.6317438999\\
\midrule
$0.01$ & $-2/3$ & 4338868952552 & 0.7259756436\\
       & $ 2/3$ & 4644473999673 & 0.7719920981\\
\bottomrule
\end{tabular}
\end{table}

In each row of \cref{tab:sarmanov}, put $l=k/2^{41}$ and
$r=(k+1)/2^{41}$. Rational substitution in \eqref{eq:sumtail}
gives $T_0(l)>q>T_0(r)$ and
\[
 h<\frac{l+T_1(r)/q}{3}
 \le H_q(f_\theta)\le\frac{r+T_1(l)/q}{3}<h+10^{-10},
\]
where the middle inequalities follow from \eqref{eq:shortfallbracket}.
At $q=0.05$ we round the family extrema inward. By continuity
in \cref{prop:sarmanov}, in millions of dollars,
\[
 [5.916,6.317]\subseteq 10\mathcal A_{1/20}\subseteq 10A_n
 \qquad\text{for every }n .
\]
Thus no refinement of the tests in \cref{thm:exact} can settle
the verdict. The full class extends beyond both family extrema
by \cref{sec:witnesses}.

The two rows closest to the \$6~million limit give $H_{0.05}$
just below and just above $0.6$. By \cref{prop:sarmanov} a unique
parameter gives equality. Within this family a breach occurs exactly when
\[
 \theta>\theta_{\rm lim},\qquad -0.406502<\theta_{\rm lim}<-0.406501 .
\]
At $\theta_{\rm lim}$ the probability that all three desks lose is
about $12.037\%$. Independence puts that probability at $12.5\%$ and
implies a breach. Even exact pair laws leave every admissible $\theta$
possible.

Within this family, the probability of a simultaneous loss on all
three desks determines $\theta$ by \eqref{eq:octant}. Under the
curvature bound alone, even reporting this probability together
with portfolio VaR can leave the decision unresolved.

\begin{corollary}\label{cor:fixeddecision}
In the three-desk example two admissible laws agree on every pair
distribution, the portfolio's 95th percentile and the probability
that all three desks lose. Their 95\% expected shortfalls lie
strictly on opposite sides of \$6~million.
\end{corollary}
\begin{proof}
The models at $\theta=\pm2/3$ in \cref{tab:sarmanov} have different
cutoffs. Start at $f_{\theta_{\rm lim}}$, whose normalized
shortfall is exactly $0.6$. Its cutoff $t$ for the average loss
lies in $(0,1)$ since $\Prob_{\theta_{\rm lim}}(L>0)\ge1/6$.
By \cref{prop:sarmanov}, $(t,t,t)$ is a strict point on the cutoff
plane. Use $P(v)=v_1v_2v_3$ in \eqref{eq:bump}, with the ball
centered there and contained in $(0,1)^3$. Both signs preserve
every pair and the cutoff. The probability that all three lose
also stays fixed because the change integrates to zero in this
octant. Since $P((1,1,1)/3)\ne0$, the two shortfalls lie on
opposite sides of $0.6$.
\end{proof}
Both perturbed laws lie outside the Sarmanov family. The
construction at fixed VaR gives no numerical lower bound on the gap.

\subsection{Error bounds from pair samples alone}
Suppose now that the manager observes only pairs, each from a
fresh independent scenario. The pair to request next may depend
on previous observations. For $\theta=\pm2/3$, every requested
pair has the same conditional law in both models. Hence any
randomized rule that must issue a verdict reports a breach with
the same probability $p$ in both. Its error probabilities are
$p$ and $1-p$. The larger of these is at least $1/2$.

The gap between the two normalized 95\% shortfalls exceeds
$0.04014$ by \cref{tab:sarmanov}. The half-gap bound in
\cref{sec:sample} therefore puts the expected absolute error of
any estimate from these pairs above \$200,000 in at least one
model. This bound uses the two family extrema, whose VaRs differ.

\subsection{The value of pair samples at independence}\label{sec:experiments}
The pair laws remain unknown. Before sampling, the manager chooses
how many independent scenarios to buy for each pair and for all
three desks. We use the Sarmanov family to evaluate estimators that
do not assume its form. With exact pair laws, buying more pairs
would give no further information.

For 95\% and 99\% CVaR at $P_0$, fix the complete sample size and
compute the variance components in \cref{thm:eff}. Both tail masses have
$b=3-3t_0<2$. Integrating over the deficit $1-X_i$ gives
\[
 (I p)(b)=\tfrac3{10}\int_0^b (1+2u-u^2)p(b-u)\dd u .
\]
For $p(b)=b$ put $M_k=I^k[(I^{3-k}p)^2](b)$. Then
$M_k=9q^2P_0h_B^2$ for $|B|=k$. Orthogonality and binomial inversion give
\[
 v_k=\frac{1}{9q^2}\sum_{j=0}^k(-1)^{k-j}\binom{k}{j}M_j .
\]
Each $M_j$ is nondecreasing in $b$. Rational bisection of the cutoff
and polynomial integration with opposite endpoints for positive and
negative terms give the first four numerical columns of \cref{tab:allocation}.
At a fixed number of complete observations, exact pair laws leave
$28\%$ of the leading mean squared error for 95\% CVaR and
$51\%$ for 99\% CVaR.

\paragraph{Allocation at fixed cost}
Now fix the total budget and apply \cref{cor:balanced}.
A complete scenario costs one unit. We choose a hypothetical pair
price $c=1/5$ between the two critical prices in \cref{tab:allocation}.
Compare 13 complete observations with 10 complete observations
and five of each pair at the same cost.
Per block, observations of each desk rise from 13 to 20 and those
of each pair rise from 13 to 15. Observations of all three desks
fall from 13 to 10. Spending $s=3/13$ on pairs therefore increases
the contribution of $v_3$ by a factor of $13/10$. We repeat the
block an even number of times and use \cref{sec:crossfit} with
$r=1/2$, so the pair and singleton coefficients are $1/3$ and
$-1/12$ respectively.
To enclose an interior optimal share we bisect the zero of
$F'_{1/5}$ using unrounded variance bounds.

\begin{table}[!htbp]
\centering
\caption{Variance components per subset at independence and the effect
of buying pairs. The optimal share minimizes $F_{1/5}(s)$. The last
column compares the mixed plan at $s=3/13$ with the complete plan.}
\label{tab:allocation}
\setlength{\tabcolsep}{3pt}
\begin{tabular}{@{}crrrrrrr@{}}
\toprule
& \multicolumn{4}{c}{Fixed complete sample size} &
\multicolumn{3}{c}{Fixed budget, $c=1/5$}\\
\cmidrule(lr){2-5}\cmidrule(l){6-8}
Confidence & $v_1$ & $v_2$ & $v_3$ & $v_3/V_0$ & $c_*$ &
Optimal share & $F_{1/5}(3/13)/V_0$\\
\midrule
95\% & 0.029273 & 0.058390 & 0.102968 & 0.281365 & 0.31954 & 0.23111 & 0.93660\\
99\% & 0.024521 & 0.104545 & 0.404593 & 0.510984 & 0.19397 & 0 & 1.06796\\
\bottomrule
\end{tabular}
\end{table}
At 95\% confidence, spending $3/13$ of the budget on pairs
nearly minimizes the leading mean squared error at independence.
At 99\% confidence, the same pair price exceeds $c_*$ and the
optimum allocates the entire budget to complete observations.

\subsection{A paired simulation at independence}

At a budget of 1,300, the mixed design buys 1,000 complete rows.
A training fold has just five observations in its worst one percent.
We compare the resulting estimate with the empirical shortfall
of 1,300 complete rows at $P_0$, then repeat at four times the budget.

We run 8,192 independent replicates per budget. In each replicate
the mixed plan uses the first $10T/13$ of the benchmark's $T$
complete rows and three independent pair samples of size $5T/13$
each. Both tail masses use the same draws. We generate each
coordinate by inverting $G(x)=1/2+3x/5-x^3/10$ on $[-1,1]$.
Rational integration brackets each shortfall in an interval of
width below $5\cdot10^{-12}$. Our targets are the midpoints,
which round to $0.6125820571$ and $0.7520715522$.

\begin{table}[!hbp]
\centering
\caption{Mean squared errors (MSE) for normalized losses at independence,
multiplied by $10^6$.
The ratio divides unrounded mixed MSE by complete MSE. The last column
gives its paired Monte Carlo standard error.}
\label{tab:paired}
\begin{tabular}{@{}rcrrrr@{}}
\toprule
Budget $T$ & Confidence & Complete & Mixed & Ratio & Paired SE\\
\midrule
1,300 & 95\% & 287 & 262 & 0.911 & 0.014\\
      & 99\% & 621 & 670 & 1.079 & 0.016\\
5,200 & 95\% & 70.4 & 66.6 & 0.946 & 0.014\\
      & 99\% & 152 & 162 & 1.063 & 0.015\\
\bottomrule
\end{tabular}
\end{table}

Let $A$ and $B$ denote squared errors for the mixed and complete
plans, respectively. The paired delta-method standard error of
$\widehat R=\bar A/\bar B$ is the sample standard deviation of
$A-\widehat R B$ divided by $\sqrt{8192}\,\bar B$. It measures
simulation noise conditional on $P_0$.

At the smaller budget the estimated root mean squared error for
95\% CVaR falls from about \$170,000 to \$162,000. For 99\% CVaR it
rises from about \$249,000 to \$259,000. We obtain these amounts
by multiplying the square roots of the unrounded entries in
\cref{tab:paired} by \$10,000. At the larger budget, the MSE ratios of $0.946$ and $1.063$ compare
with the asymptotic values $0.937$ and $1.068$ in \cref{tab:allocation}.

\subsection{Classification errors near the limit}\label{sec:decision}

Report a breach when the estimated 95\% CVaR exceeds \$6~million.
At $\theta=-0.5$ and $-0.3$, bisection as in \cref{sec:cutoffs}
gives true CVaRs of about \$5.970~million and \$6.034~million,
respectively. We count false breaches in the first model and
missed breaches in the second.

We use the same estimators and plans, again sharing complete rows
and drawing fresh independent pairs. To draw a complete row
from $f_\theta$, accept a proposal $(x,y,z)$ from $f_0$ with
probability $(1+\theta xyz)/(1+|\theta|)$. Neither estimator uses
$\theta$. We run 8,192 independent paired repetitions per row of
\cref{tab:decision}.

\begin{table}[!htbp]
\centering
\caption{Error rates for the 95\% CVaR limit (\%). Differences
(mixed minus complete) and their paired Monte Carlo standard errors
are in percentage points and use unrounded rates.}
\label{tab:decision}
\begin{tabular}{@{}lrrrrr@{}}
\toprule
Error ($\theta$) & Budget & Complete & Mixed & Difference & Paired SE\\
\midrule
False breach ($-0.5$) & 1,300 & 40.1 & 39.6 & $-0.54$ & 0.53\\
                      & 5,200 & 34.6 & 34.3 & $-0.29$ & 0.53\\
Missed breach ($-0.3$) & 1,300 & 43.6 & 44.4 & $+0.76$ & 0.55\\
                       & 5,200 & 35.6 & 35.2 & $-0.39$ & 0.52\\
\bottomrule
\end{tabular}
\end{table}

All eight observed error rates exceeded one third. Each has a
Monte Carlo standard error below 0.56 percentage points.
For each contrast we multiply the sample standard deviation of
the paired indicator differences by $100/\sqrt{8192}$.
No absolute difference exceeds two paired standard errors.

\subsection{Dependence and the efficiency of pair sampling}
\label{sec:dependence}

We retain the sampling plans and estimators used at independence.
As $\theta$ varies, every pair has the same distribution, but the
cutoff for the portfolio changes. To evaluate the limiting MSE ratio
\eqref{eq:achieved}, we compute the variance of $Y$ and its covariance
with the correction $D$ at each new cutoff.

\begin{proposition}\label{prop:purchase}
For $r=1/2$ and $c=1/5$, the limiting ratio $R(\theta)$
in \eqref{eq:achieved} is strictly decreasing on $[-2/3,2/3]$
at both tail masses below.
\[
\begin{array}{c@{\qquad}rr@{\qquad}r}
 q & \max_\theta R(\theta)&\min_\theta R(\theta)&
 \text{Break-even price for the family}\\ \hline
 0.05 &1.01066&0.89286&0.19086\\
 0.01 &1.16145&1.03306&0.07953
\end{array}
\]
Entries are rounded. At $q=0.05$ there is one crossing of $R(\theta)=1$,
between $-0.5906360$ and $-0.5906359$. At $q=0.01$ the mixed estimate has
larger asymptotic risk throughout. The last column gives the supremum
of pair prices at which this fixed mix improves on complete draws
for every law in the family with this estimator.
\end{proposition}

\begin{proof}
In \eqref{eq:achieved} the cost factor is $13/10$ and $3/r=6$.
Put $b=3-3t_\theta$ and $u_i=1-X_i$, so $Y=(b-\sum_i u_i)_+$.
Use $I$ and $p(b)=b$ from \cref{sec:experiments}. Let $J$ insert an
additional factor $1-u$ into the integrand defining $I$.
Extend the resulting functions by zero for negative arguments.
Write $a=Ip$, $e=I^2p$, $\mu=I^3p$ and $\eta=J^3p$.
Then $m_{12}=a(b-u_1-u_2)$ and $m_1=e(b-u_1)$.
For $0<b<2$ the cutoff and variance equations are
\[
 q=I^3 1+\theta J^3 1,\qquad
 \sigma_\theta^2=I^3(p^2)+\theta J^3(p^2)-(\mu+\theta\eta)^2,
\]
with all polynomials evaluated at $b$. To calculate the variance
saving at a fixed $b$, put
\begin{align*}
 B_0&=I^2(a^2)-\tfrac12 I(e^2)-\tfrac12\mu^2,\\
 2A&=2J^2(a\,Jp)-J(e\,J^2p)-\mu\eta,\\
 E&=\tfrac23 J((Ja)^2)-\tfrac13(Je)(J^2a).
\end{align*}
Then $\operatorname{Cov}_\theta(Y,D)=B_0+\theta A$ and
$\Var_\theta(D)+6\Var_0(D_{12})=B_0+\theta E$.
Indeed at zero tilt each singleton component has coefficient $1/2$
in $D$ and $1/4$ in each of two controls. Each pair component has
coefficient $1/3$ in both $D$ and its one control. By orthogonality
both expressions equal $\E_0[YD]-\mu^2/2=B_0$.

For the tilt terms, weight product expectations by $X_1X_2X_3$.
Twice the weighted expectation of $YD$ gives the first two terms
of $2A$. The mean of $D$ stays $\mu/2$. In $D^2$ only products
of two different pairs or of a pair with its omitted singleton
survive, giving respectively the two terms of $E$. Thus the net
variance saving is $B=B_0+\theta(2A-E)$.

On $[7/5,8/5]$ for $q=0.05$ and $[22/25,26/25]$ for $q=0.01$, put
$U=J^3 1$, $N=q-I^3 1$. Substitute $\theta=N/U$ and form
$P=13U^2(\sigma_\theta^2-B)/10$, $Q=U^2\sigma_\theta^2$.
For each of the four polynomials
\[
 U,\quad Q,\quad NU'-N'U,\quad P'Q-PQ'
\]
every coefficient of $(1+x)^m F((l+ux)/(1+x))$ is strictly positive,
where $F$ denotes the polynomial, $[l,u]$ the indicated
interval and $m$ the respective degree bound $12,44,20,87$.
For both tail masses the smallest coefficients exceed, respectively,
$3\cdot10^{-3}$, $7\cdot10^{-9}$, $10^{-4}$, and $10^{-17}$.
Use the binomial theorem and
$\int_0^b u^i(b-u)^j\dd u=i!j!\,b^{i+j+1}/(i+j+1)!$.
At the left endpoint $N/U>2/3$ and at the right $N/U<-2/3$.
This covers every admissible tilt exactly once and proves that
$P/Q$ increases in $b$ while $N/U$ decreases. Rational bisection
gives the table and the crossing.

At price $c$, a block costs $10+15c$. The limiting ratio becomes
$(10+15c)R(\theta)/13$, allowing integer rounding in the comparison
sample. Its maximum occurs at $-2/3$. Setting this maximum equal to
one gives the final column.
\end{proof}

For 95\% CVaR at independence, shifting a small budget share to pairs
reduces the leading MSE exactly when $c<c_*\simeq0.31954$.
For the fixed mix with $r=1/2$ to do so throughout the Sarmanov
family, the price must fall below approximately $0.19086$.

\paragraph{The risk limit and the choice of sampling plan}
The mixed plan has a smaller leading mean squared error above
$\theta\simeq-0.590636$ (\cref{prop:purchase}). At $\theta=-1/2$,
for instance, the MSE ratio is $0.988$ while CVaR is still below
the \$6~million limit. A breach occurs only above
$\theta_{\rm lim}\simeq-0.40650$ (\cref{sec:cutoffs}).

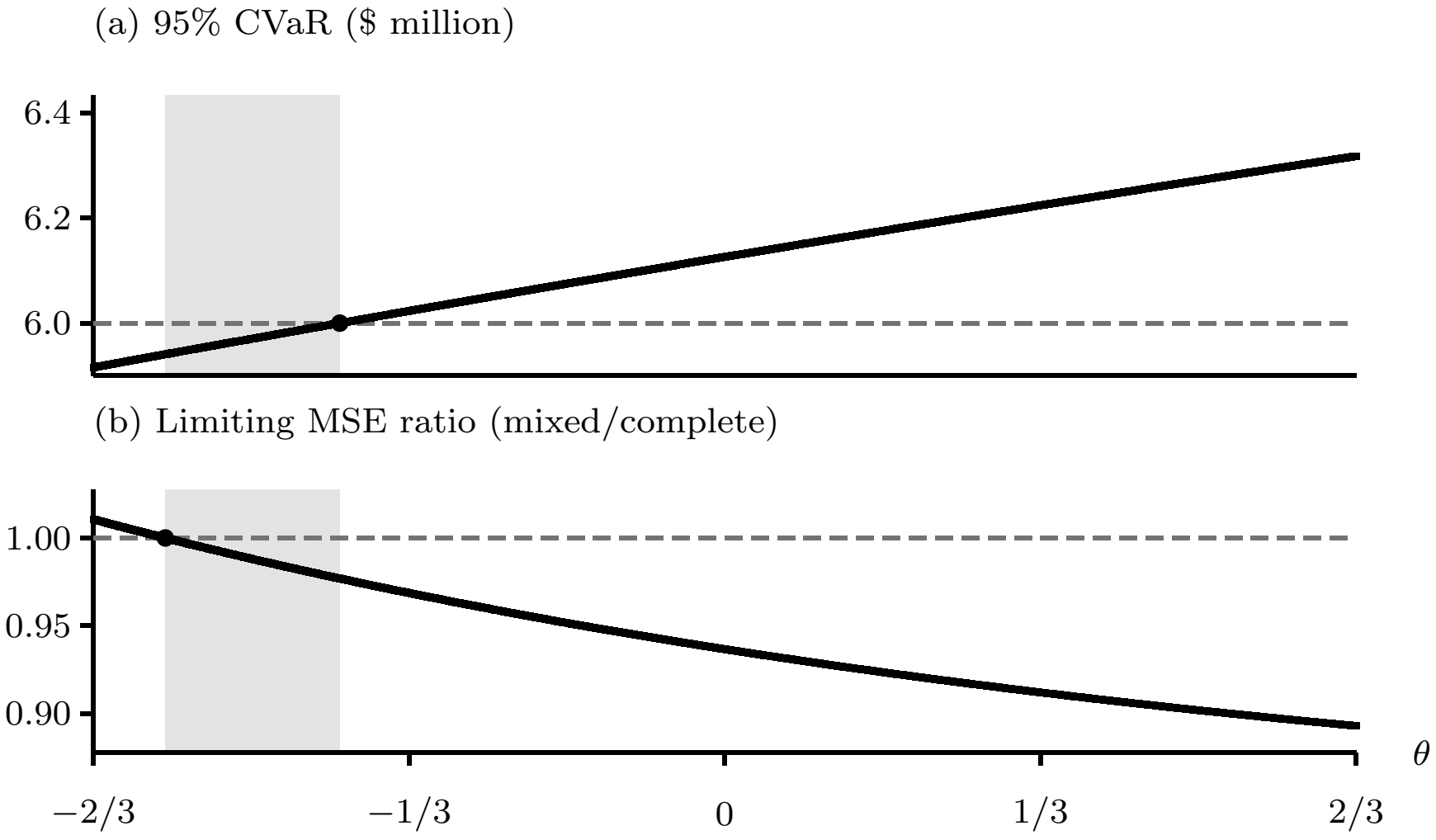
\begin{figure}[!hbp]
\centering
\begingroup\setlength{\unitlength}{1pt}\footnotesize
\begin{picture}(351,201)
\put(37,190){\makebox(0,0)[l]{(a) 95\% CVaR (\$ million)}}
\put(37,99){\makebox(0,0)[l]{(b) Limiting MSE ratio (mixed/complete)}}
\put(53.42,110){\color[gray]{0.89}\rule{39.77pt}{64pt}}
\linethickness{1.1pt}
\put(37,110){\line(1,0){288}}
\put(37,110){\line(0,1){64}}
\multiput(37,122)(6,0){48}{\color[gray]{0.45}\line(1,0){4}}
\put(53.42,24){\color[gray]{0.89}\rule{39.77pt}{60pt}}
\linethickness{1.1pt}
\put(37,24){\line(1,0){288}}
\put(37,24){\line(0,1){60}}
\multiput(37,73)(6,0){48}{\color[gray]{0.45}\line(1,0){4}}
\put(32,122){\makebox(0,0)[r]{$ 6.0$}}\put(34,122){\line(1,0){3}}
\put(32,146){\makebox(0,0)[r]{$ 6.2$}}\put(34,146){\line(1,0){3}}
\put(32,170){\makebox(0,0)[r]{$ 6.4$}}\put(34,170){\line(1,0){3}}
\put(32,33){\makebox(0,0)[r]{$ 0.90$}}\put(34,33){\line(1,0){3}}
\put(32,53){\makebox(0,0)[r]{$ 0.95$}}\put(34,53){\line(1,0){3}}
\put(32,73){\makebox(0,0)[r]{$ 1.00$}}\put(34,73){\line(1,0){3}}
\put(37,21){\line(0,1){3}}\put(37,10){\makebox(0,0){$ -2/3$}}
\put(109,21){\line(0,1){3}}\put(109,10){\makebox(0,0){$ -1/3$}}
\put(181,21){\line(0,1){3}}\put(181,10){\makebox(0,0){$ 0$}}
\put(253,21){\line(0,1){3}}\put(253,10){\makebox(0,0){$ 1/3$}}
\put(325,21){\line(0,1){3}}\put(325,10){\makebox(0,0){$ 2/3$}}
\put(340,24){\makebox(0,0){$\theta$}}
\linethickness{1.55pt}
\qbezier[80](37.00,111.91)(45.24,113.42)(53.42,114.90)
\qbezier[80](53.42,114.90)(54.60,115.11)(55.77,115.32)
\qbezier[80](55.77,115.32)(65.12,117.01)(74.40,118.66)
\qbezier[80](74.40,118.66)(83.68,120.32)(92.90,121.95)
\qbezier[80](92.90,121.95)(93.05,121.97)(93.20,122.00)
\qbezier[80](93.20,122.00)(102.27,123.60)(111.28,125.18)
\qbezier[80](111.28,125.18)(120.44,126.78)(129.54,128.35)
\qbezier[80](129.54,128.35)(138.64,129.92)(147.69,131.47)
\qbezier[80](147.69,131.47)(156.75,133.01)(165.75,134.53)
\qbezier[80](165.75,134.53)(174.75,136.06)(183.71,137.55)
\qbezier[80](183.71,137.55)(192.67,139.05)(201.59,140.52)
\qbezier[80](201.59,140.52)(210.51,141.99)(219.40,143.44)
\qbezier[80](219.40,143.44)(228.28,144.90)(237.13,146.32)
\qbezier[80](237.13,146.32)(245.98,147.75)(254.80,149.16)
\qbezier[80](254.80,149.16)(263.62,150.56)(272.42,151.95)
\qbezier[80](272.42,151.95)(281.21,153.34)(289.98,154.70)
\qbezier[80](289.98,154.70)(298.76,156.07)(307.51,157.42)
\qbezier[80](307.51,157.42)(316.26,158.76)(325.00,160.09)
\qbezier[80](37.00,77.26)(45.24,75.05)(53.42,73.00)
\qbezier[80](53.42,73.00)(54.60,72.70)(55.77,72.41)
\qbezier[80](55.77,72.41)(65.12,70.09)(74.40,67.94)
\qbezier[80](74.40,67.94)(83.68,65.80)(92.90,63.81)
\qbezier[80](92.90,63.81)(93.05,63.78)(93.20,63.75)
\qbezier[80](93.20,63.75)(102.27,61.80)(111.28,59.99)
\qbezier[80](111.28,59.99)(120.44,58.15)(129.54,56.44)
\qbezier[80](129.54,56.44)(138.64,54.73)(147.69,53.14)
\qbezier[80](147.69,53.14)(156.75,51.56)(165.75,50.08)
\qbezier[80](165.75,50.08)(174.75,48.60)(183.71,47.22)
\qbezier[80](183.71,47.22)(192.67,45.84)(201.59,44.55)
\qbezier[80](201.59,44.55)(210.51,43.27)(219.40,42.06)
\qbezier[80](219.40,42.06)(228.28,40.86)(237.13,39.74)
\qbezier[80](237.13,39.74)(245.98,38.61)(254.80,37.56)
\qbezier[80](254.80,37.56)(263.62,36.51)(272.42,35.52)
\qbezier[80](272.42,35.52)(281.21,34.54)(289.98,33.61)
\qbezier[80](289.98,33.61)(298.76,32.69)(307.51,31.82)
\qbezier[80](307.51,31.82)(316.26,30.96)(325.00,30.14)
\put(53.42,73){\circle*{4}}\put(93.20,122){\circle*{4}}
\end{picture}\endgroup
\caption{Portfolio risk and sampling efficiency at $r=1/2$ and
$c=1/5$. The dashed lines mark the \$6~million limit and an MSE
ratio of one. In the shaded region the portfolio meets the limit
and the mixed plan has the smaller asymptotic MSE.}
\label{fig:thresholds}
\end{figure}

For \cref{fig:thresholds,tab:decisions} we use $q=1/20$ and
$\theta=N/U$ in \cref{prop:purchase}. CVaR in millions of dollars
is $(10/3)[3-b+(\mu+\theta\eta)/q]$. Since $R=P/Q$ increases in $b$,
bisection of the cutoff bounds both quantities.

\begin{table}[H]
\centering
\caption{Values on the two curves in \cref{fig:thresholds}.
The ratio is the large-sample limit of mixed MSE divided by
complete-sample MSE at equal cost.}
\label{tab:decisions}
\begin{tabular}{@{}lrrrrr@{}}
\toprule
$\theta$ & $-2/3$ & $-1/2$ & $-3/10$ & $0$ & $2/3$\\
\midrule
95\% CVaR (\$ million) & 5.916 & 5.970 & 6.034 & 6.126 & 6.317\\
MSE ratio & 1.011 & 0.988 & 0.965 & 0.937 & 0.893\\
\bottomrule
\end{tabular}
\end{table}

\section{Discussion}\label{sec:audit}
A portfolio limit can be easier to assess than expected shortfall
itself. If the attainable set is nonempty and lies strictly on
one side of the limit, a finite level of the hierarchy certifies
compliance or a breach. At equality, convergence of the upper
bounds alone need not yield a finite certificate.

For the three desks, 95\% expected shortfall can fall on either
side of \$6~million. In the Sarmanov family the exact probability
that all three desks lose determines the interaction and hence settles
the decision. Under the curvature bound alone, two laws can agree
on that probability, every pair distribution, and the portfolio
quantile yet differ in the severity of losses above it
(\cref{cor:fixeddecision}).

Near the product laws of \cref{thm:eff}, achieving local minimax
mean squared error of order $1/T$ requires spending a positive
share of the budget $T$ on complete observations. The optimal
shares depend on the product law. For the three desks at independence
a pair explains two thirds of the variance of total loss, about
$32\%$ of the variance of the excess at 95\% confidence and
$19\%$ at 99\%. With unknown margins and a pair price one fifth
that of a complete observation, allocating a small share to pairs
reduces local asymptotic mean squared error at 95\%. At 99\% the
optimal allocation buys only complete observations.

For 95\% expected shortfall the fixed mix in \cref{tab:decisions}
has a limiting MSE ratio of $0.937$ at independence and $1.011$
at $\theta=-2/3$, relative to complete sampling at equal cost.
Every pair has the same distribution in both cases.

In the two models near the \$6~million limit, the mixed plan
reduces asymptotic mean squared error. The paired simulations
leave the ranking by classification error unresolved.
In \cref{tab:decision} the largest absolute difference in observed
error rates is $0.76$ percentage
points, with a Monte Carlo standard error of $0.55$ percentage
points.

\paragraph{Supplementary material}
The supplement is available as a separate file on arXiv.
Section SM1 treats several portfolio losses simultaneously.
Sections SM2 and SM3 extend the bounds for the three desks beyond
the Sarmanov family. Section SM4 minimizes the worst limiting MSE ratio
by reweighting the pair correction for a given allocation. Section SM5 gives the numerical
inputs for SM2 and SM3.

\paragraph{Disclosure on AI Use.}
Throughout this project, we worked extensively with OpenAI's
ChatGPT and Codex to review the literature, develop theorems and proofs,
formalize selected results in Lean, run simulations, and prepare the text,
tables, and figures. We have checked all AI-generated arguments, and we
take full responsibility for the contents of this paper.

\end{document}